\documentclass[11pt]{amsart}
\usepackage[color=blue!20!white,textsize=tiny]{todonotes}

\usepackage{bm}
\usepackage{multicol}

\usepackage{mathrsfs}
\usepackage{amsmath}
\usepackage{amsthm}
\usepackage{amssymb} 
\usepackage{amsfonts}
\usepackage{tikz-cd}
\usepackage{graphicx}
\usepackage{xcolor}
\definecolor{darkgreen}{rgb}{0,0.5,0}
\usepackage[normalem]{ulem}
\usepackage{comment}

\usepackage{caption,subcaption,pinlabel}
\usepackage{graphics}
\usepackage[pagebackref=true]{hyperref}
\usepackage{scalerel}
\usepackage{comment}
\usepackage{enumitem}
\usepackage{mathtools}
\usepackage{tikz}
\usetikzlibrary{matrix,arrows,decorations.pathmorphing}
\usepackage{mathabx}
\usetikzlibrary{matrix}
\usepackage{scrextend}

\newtheorem{theorem}{Theorem}[section]
\newtheorem{lemma}[theorem]{Lemma}

\theoremstyle{definition}

\newtheorem{remark}[theorem]{Remark}

\def\Inv{\mathfrak{I}}

\def\spinc {{\operatorname{spin^c}}}

\newcommand \Hr {H_{\mathrm{red}}}
\newcommand \Hc {H_{\mathrm{conn}}}

\def\ff {{\mathbb{F}}}

\newcommand{\Z}{\mathbb{Z}}
\newcommand{\Q}{\mathbb{Q}}

\let\int\relax
\newcommand{\int}{\mathring}

\usepackage{accents}

\DeclareMathSymbol{\wtilde}{\mathord}{largesymbols}{"65}

\mathchardef\mhyphen="2D

\newcommand{\CFK}{\mathcal{CFK}}

\newcommand{\id}{\mathrm{id}}

\title[The homomorphism from the integer to the rational homology cobordism group]{On the kernel of the homomorphism from the integer to the rational homology cobordism group}

\author[I. Dai]{Irving Dai}
\address {Department of Mathematics, The University of Texas at Austin, Austin, Texas, 78712, USA }
\email{irving.dai@math.utexas.edu}

\author[A. Mallick]{Abhishek Mallick}
\address {Department of Mathematics, Dartmouth College, Hanover, New Hampshire, 03755, USA}
\email{abhishek.mallick@dartmouth.edu}

\begin{document}
\vspace*{-1cm}
\maketitle
\vspace*{-0.5cm}
\begin{abstract}
We show that the kernel of the homomorphism from the integer homology cobordism group to the rational homology cobordism group admits a $\mathbb{Z}^\infty$-subgroup. Previously, this kernel was only known to have a $\mathbb{Z}$-subgroup by work of Fintushel and Stern.
\end{abstract}

\section{Introduction}\label{sec:1}

The integer and rational homology cobordism groups $\Theta^3_{\Z}$ and $\Theta^3_{\Q}$ have received a significant amount of attention in low-dimensional topology; see for example \cite{Furuta, FintushelStern, ManolescuTriangulation, dai2023infinite, hendricks2026surgery, lin2026homologycobordism}. However, while superficially similar, $\Theta^3_{\Z}$ and $\Theta^3_{\Q}$ differ in several key structural aspects. This was first observed by Fintushel and Stern \cite{fintushel1984mu}, who showed that the Rokhlin invariant $\mu$ does not prohibit an integer homology sphere from bounding a \textit{rational} homology ball. Indeed, Fintushel and Stern proved that the Brieskorn sphere $\Sigma(2,3,7)$ bounds a rational homology ball, despite the fact that it bounds no integer homology ball since $\mu(\Sigma(2, 3, 7)) = 1$. The distinction between $\Theta^3_{\Z}$ and $\Theta^3_{\Q}$ has been further investigated by several different authors; see \cite{kimlivingston, acetolarson, akbulut2018brieskorn, savkrational, simonerational} for recent examples. Nevertheless, the kernel of the natural map induced by inclusion
\[
\psi \colon \Theta^{3}_{\mathbb{Z}} \rightarrow \Theta^{3}_{\mathbb{Q}}
\]
remains poorly understood. 

Indeed, \cite[Question 3.72a]{baykur2026k3} on the Kirby K3 problem list (see also \cite{akbulut2018brieskorn} and \cite[Problem X]{savksurvey}) asks whether $\ker \psi$ is large; e.g., admits a $\Z^\infty$-subgroup. Using the Neumann--Siebenmann invariant \cite{neumann2006invariant}, one can show that $\Sigma(2, 3, 7)$ spans a $\Z$-subgroup of $\ker \psi$. This can be upgraded to a $\Z$-summand via the techniques of \cite{dai2023infinite}. Remarkably, however, it is unknown whether other such examples \cite{akbulut2018brieskorn, savkrational, simonerational} are linearly independent with this subgroup. Although this likely the case, popular obstructions such as those coming from involutive Heegaard Floer theory fail to distinguish individual examples from $\Sigma(2, 3, 7)$ in integer homology cobordism. Hence a $\Z$-summand represents the previously-known extent of our understanding of $\ker \psi$; see the discussion surrounding \cite[Problem X]{savksurvey}.

In this article, we consider a different family of integer homology spheres and affirmatively answer the aforementioned \cite[Question 3.72a]{baykur2026k3} from the K3 problem list:

\begin{theorem}\label{thm:main}
The kernel of $\psi \colon \Theta^{3}_{\mathbb{Z}} \rightarrow \Theta^{3}_{\mathbb{Q}}$ admits a $\mathbb{Z}^{\infty}$-subgroup.
\end{theorem}

The homology spheres we use to generate the $\Z^\infty$-subgroup of Theorem~\ref{thm:main} are straightforward to construct, but curiously are not (integrally) homology cobordant to any Seifert fibered space or linear combination of Seifert fibered spaces; see Remark~\ref{rem:notseifert}. (As classes in $\Theta^3_{\Z}$, they are thus distinct from the examples of \cite{fintushel1984mu, akbulut2018brieskorn, savkrational}.) The main bulk of the article will be to establish the linear independence of these generators in $\Theta^3_{\Z}$. We do this using the involutive Floer package of Hendricks and Manolescu \cite{HM} and Hendricks, Manolescu, and Zemke \cite{HMZ}. Our examples are inspired by (and crucially build on) computations observed by Hendricks, Hom, Stoffregen, and Zemke \cite{hendricks2026surgery, quotientsf} in their work on the span of Seifert fibered spaces in $\Theta^3_{\Z}$.

\begin{remark}
As is common with involutive Floer techniques, our examples are actually linearly independent even up to $\Z/2$-homology cobordism. We thus obtain a $\Z^\infty$-subgroup in the kernel of the map $\Theta^3_{\Z/2} \rightarrow \Theta^3_{\Q}$.
\end{remark}




\subsection{Sketch of argument}
We now introduce the integer homology spheres used to generate the $\Z^\infty$-subgroup of Theorem~\ref{thm:main}. Consider the connected sum of torus knots
\[
K_n = T_{2n,4n+1} \# -2 T_{2n,2n+1}, \; \text{for $n \geq 3$ odd}
\]
and let
\[
Y_n= S^3_{+1}(4_1 \# K_n) \# -S^3_{+1}(K_n), \; \text{for $n \geq 3$ odd}.
\]
Since $4_1$ is rationally slice, we have that $4_1 \# K_n$ is rationally concordant to $K_n$. It is then evident that $S^3_{+1}(4_1 \# K_n)$ is rationally homology cobordant to $S^3_{+1}(K_n)$, and hence that the class of $Y_n$ is trivial in $\Theta^{3}_{\mathbb{Q}}$ for all $n$.

The crux of the argument is thus to verify that the $Y_n$ are linearly independent in $\Theta^3_{\Z}$. We do this using the involutive Floer local equivalence formalism of \cite{HMZ}. Recall that this takes the form of a homomorphism from the integer homology cobordism group 
\[
\Theta^3_{\Z} \rightarrow \Inv
\]
to the involutive Heegaard Floer local equivalence group $\Inv$. We assume that the reader is generally familiar with $\Inv$; see \cite[Section 8]{HMZ} for further discussion. The key simplification is that the local equivalence class of $S^3_{+1}(4_1 \# K_n)$ turns out to be algebraically trivial. We are thus left with analyzing the linear independence of the local equivalence classes of the $S^3_{+1}(K_n)$, which we do using the connected Floer homology of Hendricks, Hom, and Lidman \cite{HHL}.

\begin{figure}[h!]
\includegraphics[scale = 0.8]{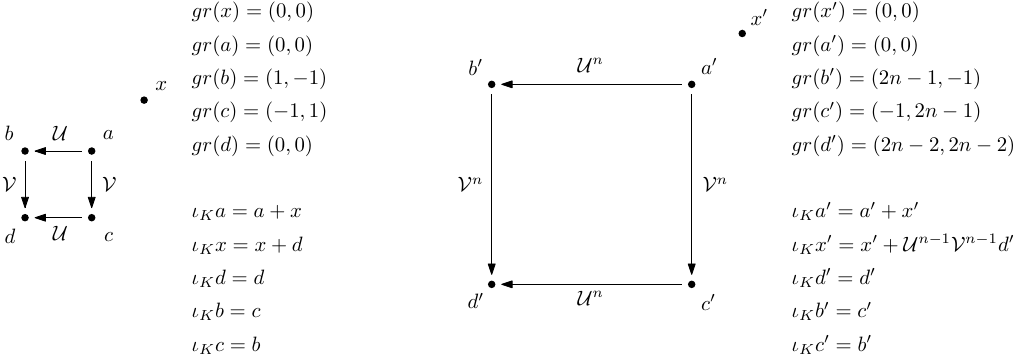}
\caption{Left: the complex $\mathcal{CFK}(4_1)$. Right: the complex $\mathcal{B}^{\vee}_n$. Arrow decorations indicate coefficients in $\partial$; e.g., $\partial a' = \mathcal{U}^n b' + \mathcal{V}^n c'$. Compare \cite[Figure 3.4]{quotientsf}.}\label{fig:iota-complexes}
\end{figure}

The knots $K_n$ have appeared before, most notably in the work of Hendricks, Hom, Stoffregen, and Zemke \cite{hendricks2026surgery, quotientsf}. Up to local equivalence, the involutive knot Floer complex of $K_n$ (for $n \geq 3$ odd) was computed in \cite[Proposition 3.5]{quotientsf}. We display this on the right in Figure~\ref{fig:iota-complexes}. The result has an extremely useful shape; this was leveraged in \cite{hendricks2026surgery, quotientsf} and will likewise be important for our application. Following \cite{quotientsf}, we denote the involutive knot Floer complex of $K_n$ (or rather, its simplified local equivalence representative) by $\mathcal{B}_n^\vee$.

\begin{remark}
It is somewhat surprising that $S^3_{+1}(4_1 \# K_n)$ is locally trivial. Some intuition for this can be gleaned from the fact that $\mathcal{B}_n^\vee$ is a generalization of $\CFK(4_1)$, which is is self-dual. Indeed, when $n = 1$, we have $\mathcal{B}_1^\vee = \CFK(4_1)$; this is shown on the left in Figure~\ref{fig:iota-complexes}. Thus, when $n = 1$, $\CFK(4_1) \otimes \mathcal{B}_1^\vee$ and all of its surgery complexes are clearly locally trivial. However, it is \textit{not} true in general that $\CFK(4_1) \otimes \mathcal{B}_n^\vee$ is locally trivial: for $n \neq 1$, the local triviality arises only after passing to surgery. It is interesting to note that $\mathcal{B}_n^\vee$ is not self-dual when $n \neq 1$. Curiously, one can show that $\CFK(4_1) \otimes \mathcal{B}_n$ (i.e., using the dual of $\mathcal{B}_n^\vee$ instead) does not become locally trivial after passing to (positive) surgery. 
\end{remark}

\subsection{Acknowledgments} We thank Kristen Hendricks, Jen Hom, Matt Stoffregen and Ian Zemke for past conversations. The first author was supported by NSF DMS-2604272. The second author was supported by NSF DMS-2604218 and a Simons Foundation travel award. Claude code was used to explore tensor products of box complexes, which led to investigating the types of complexes used in this article. No AI was used to generate any of the arguments or writing in this paper.

\section{Involutive Floer Computation}

As mentioned above, the key technical computation will be to show that $S^3_{+1}(4_1 \# K_n)$ has trivial local equivalence class. Note that by \cite[Theorem 1.6]{hendricks2026surgery}, the local class of $(+1)$-surgery is the same as that of large surgery in the zero $\spinc$-structure. Hence it suffices to compute large surgery along $4_1 \# K_n$. Moreover, the local class of surgery along $K$ depends only on the $\iota_K$-local class of $K$; see for example \cite[Proposition 2.7]{quotientsf}. Thus we may replace $\CFK(K_n)$ with the complex $\mathcal{B}_n^\vee$ of Figure~\ref{fig:iota-complexes} afforded by \cite[Proposition 3.5]{quotientsf}. 

\begin{figure}[h!]
\includegraphics[scale = 0.8]{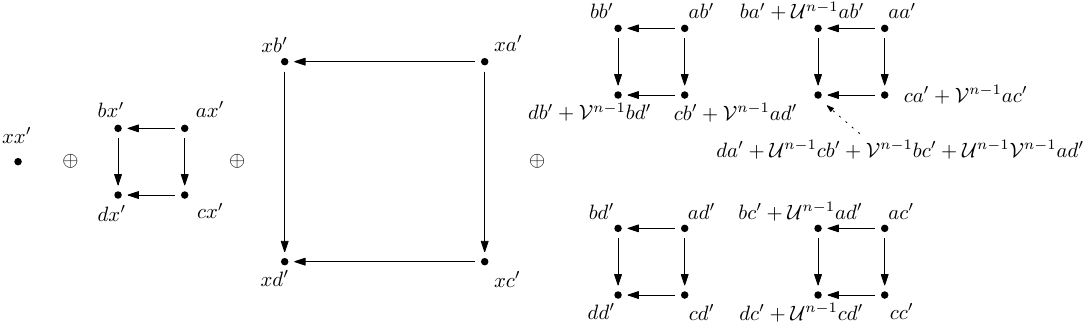}
\caption{The tensor product complex. Short arrows come with a coefficient of $\mathcal{U}$ or $\mathcal{V}$, while long arrows come with a coefficient of $\mathcal{U}^n$ or $\mathcal{V}^n$. For example, $\partial (aa') = \mathcal{U}(ba' + \mathcal{U}^{n-1}ab') + \mathcal{V}(ca' + \mathcal{V}^{n-1}ac')$.}\label{fig:full tensor product}
\end{figure}

We begin by computing $\CFK(4_1) \otimes \mathcal{B}_n^\vee$. The most involved part of this is the tensor product of the side-length-one box subcomplex of $4_1$ with the side-length-$n$ box subcomplex of $\mathcal{B}_n^\vee$. After a change-of-basis, we obtain the direct sum of four side-length-one boxes, as shown on the right in Figure~\ref{fig:full tensor product}. The full tensor product complex thus consists of the singleton generator $xx'$, a side-length-one box consisting of generators of the form $- \otimes x'$, a side-length-$n$ box consisting of generators of the form $x \otimes -$, and the aforementioned four side-length-one boxes. This is displayed in Figure~\ref{fig:full tensor product}. 

\begin{figure}[h!]
\includegraphics[scale = 0.8]{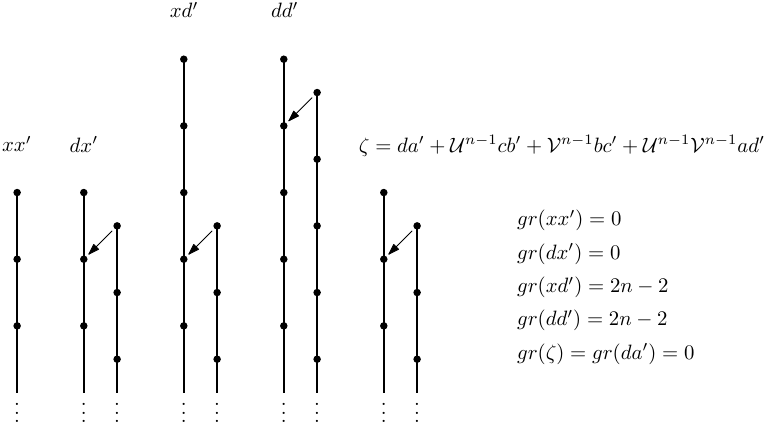}
\caption{A small model for the large surgery complex. Dots represent generators over $\ff$ while vertical segments represent multiplication by $U$. The differential is given by the diagonal arrows and extended $\ff[U]$-linearly. In this case, $n = 3$.}\label{fig:homotopy equi complex}
\end{figure}

We now pass to the large surgery subcomplex, which we consider over $\ff[U]$ (where $U = \mathcal{U} \mathcal{V}$). While the large surgery complex has many generators, it is clear that there are only five generators which contribute to homology (over $\ff[U]$). These are $xx'$, $dx'$, $xd'$, $dd'$, and the bottom-left corner of the top-right box. For convenience, we denote this generator by
\[
\zeta = da' + \mathcal{U}^{n-1} cb' + \mathcal{V}^{n-1} bc' + \mathcal{U}^{n-1}\mathcal{V}^{n-1} ad'.
\]
It follows from the structure theorem for modules over $\ff[U]$ that the full large surgery complex is homotopy equivalent to a subcomplex spanned by these five generators, together with four other generators that determine their torsion orders in homology. This is displayed in Figure~\ref{fig:homotopy equi complex}. (Moreover, the action of $\iota_K$ may be transferred onto this subcomplex.) We stress that on the level of homology, there are three $U$-torsion towers of length zero. Two of these lie in grading zero and one lies in grading $2n - 2$. There is also a single $U$-torsion tower $\ff[U]/U^n$ of length $n$ whose uppermost element lies in grading $2n - 2$. The lowermost nonzero of this tower lies in grading zero. These gradings are displayed in Figure~\ref{fig:homotopy equi complex} and are computed from Figure~\ref{fig:iota-complexes}.

\begin{figure}[h!]
\includegraphics[scale = 0.8]{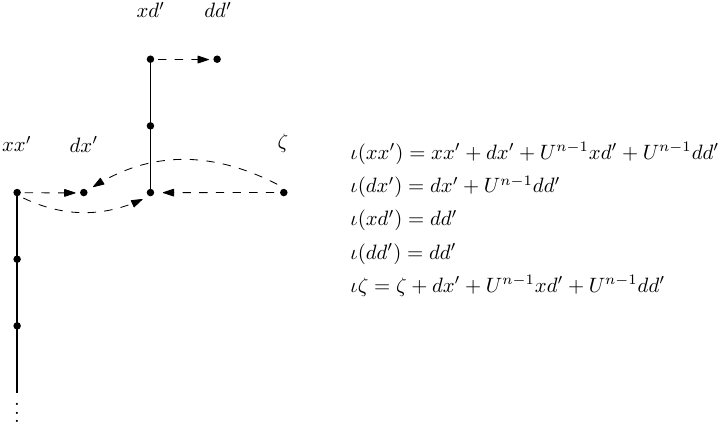}
\caption{Dashed arrows represent the action of $1 + \iota$ on the homology of the large surgery complex. For example, $\iota (xx') = xx' + dx' + U^{n-1} xd' + U^{n-1} dd'$ (although the last term is zero in homology, so the arrow is not drawn). In this case, $n = 3$.}\label{fig:iota action on homology}
\end{figure}

Since the homology of the large surgery complex is supported in even gradings, the same argument as in \cite[Lemma 4.2]{DaiManolescu} shows that the action of $\iota$ on this complex is determined (up to homotopy) by its action on homology. We thus only need calculate the action of $\iota$ on the generators $xx'$, $dx'$, $xd'$, $dd'$ and $\zeta$. By the involutive large surgery formula, this is given by the action of $\iota_K$ on these generators. Recall from the involutive connected sum formula \cite[Theorem 1.1]{Zemkeconnected} that
\[
\iota_K = (\id | \id + \Phi | \Psi)( \iota_{4_1} |\iota_{\mathcal{B}_n^\vee}).
\]
Computing $\iota_K$ on $xx'$, $dx'$, $xd'$, and $dd'$ is straightforward. Suppressing subscripts, it follows from the $\iota_K$-actions of Figure~\ref{fig:iota-complexes} that
\begin{align}
\label{eq:easyiota}
\begin{split}
(\iota | \iota)(x | x') &= (x + d)| (x' + \mathcal{U}^{n-1} \mathcal{V}^{n-1} d') = x|x' + d|x' + U^{n-1} x|d' + U^{n-1} d | d' \\
(\iota | \iota)(d | x') &= d | (x' + \mathcal{U}^{n-1} \mathcal{V}^{n-1} d') = d|x' + U^{n-1} d | d' \\
(\iota | \iota)(x | d') &= (x + d) | d' = x|d' + d | d' \\
(\iota | \iota)(d | d') &= d | d'
\end{split}
\end{align}
Since $\Phi|\Psi$ is easily seen to vanish on all these generators, the prefactor $\id | \id + \Phi | \Psi$ is just the identity. The above identities thus give the computation of $\iota_K$ on on $xx'$, $dx'$, $xd'$, and $dd'$. For the fifth generator, we compute 
\begin{align*}
(\iota | \iota)(\zeta) &= \iota d | \iota a' + \mathcal{V}^{n-1} \iota c | \iota b' + \mathcal{U}^{n-1}  \iota b | \iota c' + \mathcal{V}^{n-1} \mathcal{U}^{n-1} \iota a | \iota d' \\
&= d|(a' + x') + \mathcal{V}^{n-1} b|c' + \mathcal{U}^{n-1} c | b' + \mathcal{V}^{n-1}\mathcal{U}^{n-1} (a + x) | d' \\
&= \zeta + d|x' + U^{n-1} x| d'.
\end{align*}
Importantly, however, the prefactor $\id | \id + \Phi | \Psi$ does \textit{not} vanish on $\zeta$, as $(\Phi | \Psi)(c|b') = d|(\mathcal{V}^{n-1}d')$. We thus conclude
\begin{equation}\label{eq:hardiota}
\iota \zeta = \zeta + d|x' + U^{n-1} x|d' + U^{n-1} d|d'.
\end{equation}
The action of $\iota$ on the homology of large surgery is displayed in Figure~\ref{fig:iota action on homology}.

\begin{remark}
Although it is unimportant for the argument, it is curious to note that the class of $d|d'$ is $U$-torsion of order one. For $n \neq 1$, we thus have that the term $U^{n-1} d|d'$ appearing in $\iota (x|x')$, $\iota (d|x')$, and $\iota \zeta$ is zero in homology. A similar computation to the $n = 1$ case appears in \cite[Section 3.1]{DKMPS}; compare \cite[Table 1]{DKMPS}.
\end{remark}

We thus finally obtain:

\begin{lemma}\label{lem:fundamentallemma}
The involutive local equivalence class of $S^3_{+1}(4_1 \# K_n)$ is trivial. 
\end{lemma}
\begin{proof}
It suffices to show that the complex of Figure~\ref{fig:homotopy equi complex} (equipped with the involution whose action on homology is given in Figure~\ref{fig:iota action on homology}) is locally trivial. We construct local maps between the target complex and the trivial complex $\ff[U]$. The map into the target complex is given by sending the generator of $\ff[U]$ to $xx' + \zeta$; \eqref{eq:easyiota} and \eqref{eq:hardiota} show that $xx' + \zeta$ is $\iota$-invariant. For the map out of the target complex, note that there cannot be any $\iota$-arrows going into $xx'$. Indeed, the four generators $dx'$, $xd'$, $dd'$, and $\zeta$ have no $\iota$-arrows into $xx'$ (since these would appear on the level of homology), while all other generators have odd grading. Hence we obtain an involutive local map out of the target complex by quotienting out Figure~\ref{fig:homotopy equi complex} by the span of the eight generators other than $xx'$.
\end{proof}

\section{Proof of the Main Theorem}

\begin{figure}[h!]
\includegraphics[scale = 0.8]{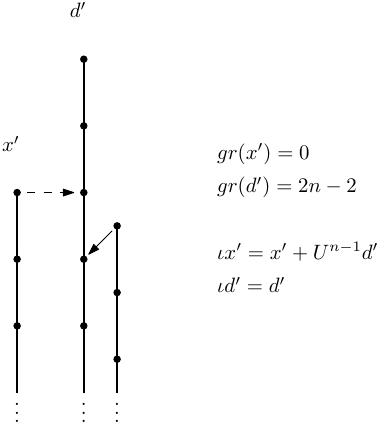}
\caption{The large surgery complex $Z_n$ of $\mathcal{B}_n^\vee$, considered as a singly-graded complex over $\ff[U]$ (where $U = \mathcal{U} \mathcal{V}$). The differential is given by the diagonal arrow and extended $\ff[U]$-linearly. Dashed arrows represent the action of $1 + \iota$. In this case, $n = 3$.}\label{fig:Zn}
\end{figure}

We now prove Theorem~\ref{thm:main}. Recall that 
\[
Y_n = S^3_{+1}(4_1 \# K_n) \# - S^3_{+1}(K_n). 
\]
By Lemma~\ref{lem:fundamentallemma}, the local class of $S^3_{+1}(4_1 \# K_n)$ is trivial. Hence it suffices to show that the local classes of $S^3_{+1}(K_n)$ (for $n \geq 3$ odd) are linearly independent in $\Inv$. By \cite[Theorem 1.6]{hendricks2026surgery}, the local class of $S^3_{+1}(K_n)$ is the same as that of large surgery along $K_n$ in the zero $\spinc$-structure. Replacing $\CFK(K_n)$ with $\mathcal{B}_n^\vee$ and consulting Figure~\ref{fig:iota-complexes}, we thus have that the local class of $S^3_{+1}(K_n)$ is represented by the complex $Z_n$ displayed in Figure~\ref{fig:Zn}.

Our goal is thus to show that the $Z_n$ are linearly independent in $\Inv$. For this, we use the connected Floer homology $\Hc$ of Hendricks, Hom, and Lidman \cite{HHL}. Our analysis will depend on the following simple lemma:  

\begin{lemma}\label{lem:tower}
For any $n \geq 3$ odd and $k \geq 1$, the connected homology $\Hc(kZ_n)$ contains a $U$-torsion tower $\ff[U]/U^n$ of length $n$.
\end{lemma}
\begin{proof}
First observe that $Z_n$ admits an local map into the trivial complex, but there is no local map from the trivial complex into $Z_n$. For the former, we simply quotient out by the two generators to the right of $x'$ in Figure~\ref{fig:Zn}. To see the latter, we simply note that neither $x'$ nor $x' + U^{n-1}d'$ are $\iota$-equivariant. Hence
\[
Z_n < 0
\]
in the partial order on $\Inv$. But this means that
\[
k Z_n < 0
\]
for any $k \geq 1$.\footnote{To see the strict inequality: dualizing the local map from $Z_n$ into the trivial complex gives a local map from the trivial complex into $Z_n^\vee$. If there were a local map from the trivial complex into $kZ_n$, then by tensoring $k-1$ times with the previous map, we would obtain a local map from the trivial complex into $Z_n$, which does not exist.} In particular, $kZ_n$ is not locally trivial. Now, it follows from \cite[Proposition 4.6]{HHL} that $\Hc$ of an $\iota$-complex vanishes if and only if it is locally trivial; hence $\Hc(kZ_n) \neq 0$. However, $\Hc(kZ_n)$ is a summand of the reduced homology $\Hr(kZ_n)$. By the K{\"u}nneth formula, $\Hr(kZ_n)$ contains only $U$-torsion towers $\ff[U]/U^n$ of length $n$, since this is the case for $\Hr(Z_n)$. The claim immediately follows.
\end{proof}

Following a similar analysis as in \cite[Lemma 7.10]{DHM}, we easily obtain the desired proof:

\begin{proof}[Proof of Theorem~\ref{thm:main}]
We have seen that it suffices to prove the $Z_n$ are linearly independent in $\Inv$. Fix an arbitrary $n$ and let $k \geq 1$; we show that $kZ_n$ does not lie in the span of $Z_i$ for $i < n$. As shown in \cite[Lemma 7.10]{DHM}, if $C$ is a complex such that $\Hc(C)$ has a $U$-torsion tower of length $\ell$, and we have a collection of complexes $C_i$ such that no $\Hc(C_i)$ has a torsion tower of length $\ell$, then $C$ cannot lie in the span of the $C_i$. We then immediately see that $k Z_n$ cannot lie in the span of $Z_i$ for $i < n$. Indeed, Lemma~\ref{lem:tower} shows that $\Hc(kZ_n)$ admits a $U$-torsion tower of length $n$, while the $Z_i$ have $U$-torsion lengths strictly less than $n$.
\end{proof}

\begin{remark}\label{rem:notseifert}
It is interesting to note that our examples $Y_n$ are not (integrally) homology cobordant to any linear combination of Seifert fibered spaces. Indeed, we have seen that the local class of $Y_n$ is the same as that of (the dual of) $Z_n$. It is straightforward to check that the connected homology of $Z_n$ consists of a $U$-torsion tower of length $n$ whose lowermost element lies in grading zero. (Here, we disregard the grading shift conventions of \cite[Definition 3.11]{HHL}.) However, the connected homologies of linear combinations of Seifert fibered spaces were computed by the first author in \cite[Theorem 1.1]{DaiConnected}; $\Hc(Z_n)$ does not appear among them.\footnote{Linear combinations of Seifert fibered spaces either start with a downwards-pointing tower whose uppermost element lies in the same grading as the $d$-invariant, or an upwards-pointing tower whose lowermost element lies in grading \textit{one higher} than the $d$-invariant. Here, $Z_n$ has an upwards-pointing tower, but its lowermost element lies in the wrong grading.} In particular, no $Y_n$ is (integrally) homology cobordant to any of the known Brieskorn spheres bounding rational homology balls.
\end{remark}

\begin{remark}\label{rem:notsummand}
It is also instructive to note that the almost $\iota$-class of $Z_n$ (in the sense of \cite{dai2023infinite}) vanishes. Hence the $Z_n$ are not distinguished by the homomorphisms of \cite{dai2023infinite}. In particular, our argument does not immediately produce a $\Z^\infty$-summand in $\ker \psi$.
\end{remark}

\bibliographystyle{amsalpha}
\bibliography{bib}

\end{document}